\documentclass[a4paper,
fontsize=11pt,%
oneside,%
numbers=enddot]{scrartcl}
\KOMAoptions{DIV=15}    
\usepackage[utf8]{inputenc}
\usepackage[T1]{fontenc}
\usepackage{graphicx}
\usepackage{textcomp}
\usepackage[fleqn]{amsmath}
\usepackage{amsthm}
\usepackage{amssymb}
\usepackage{amsfonts}
\usepackage{accents}
\usepackage{soul}
\usepackage{pifont}        
\usepackage{libertine}
\usepackage[libertine,
slantedGreek,
nosymbolsc,
nonewtxmathopt,
subscriptcorrection]{newtxmath}
\usepackage[scaled=0.95,varqu,varl]{inconsolata}
\usepackage[scr=boondox]{mathalpha}   
\usepackage{euscript}   
\usepackage{leftindex}
\allowdisplaybreaks[1]  
\numberwithin{equation}{section}    
\usepackage[svgnames,hyperref]{xcolor}
\definecolor{orng}{HTML}{F35400}
\definecolor{bleu}{HTML}{BCE6F2}
\definecolor{dblue}{HTML}{0455BF}
\definecolor{dgreen}{HTML}{02724A}
\definecolor{dgreen2}{HTML}{025951}
\definecolor{dred}{HTML}{D90404}
\definecolor{dviolet}{HTML}{42208C}
\definecolor{labelkey}{HTML}{025951}
\definecolor{refkey}{HTML}{025951}
\definecolor{refkey}{rgb}{0,0.6,0.0}
\definecolor{Brown}{rgb}{0.45,0.0,0.05}
\definecolor{dgreen}{rgb}{0.00,0.49,0.00}
\definecolor{dblue}{rgb}{0,0.18,0.75}
\definecolor{lblue}{rgb}{0,0.7,0.75}
\definecolor{dviolet}{HTML}{9400D3}
\definecolor{pblue}{rgb}{0.1176,0.5647,1}
\definecolor{nblue}{rgb}{0.2,0.3,1}
\definecolor{pgreen}{rgb}{0.1961,0.8039,0.1961}
\definecolor{ngreen}{rgb}{0.0,0.6,0.3}
\definecolor{pred}{rgb}{1.0,0.2706,0.0}
\definecolor{magenta}{HTML}{ff00ff}
\definecolor{hotmagenta}{rgb}{1.0, 0.11, 0.81}
\definecolor{dorng}{rgb}{0.91,0.41,0.17}
\definecolor{dgray}{rgb}{0.41,0.41,0.41}
\definecolor{azure}{rgb}{0.0, 0.5, 1.0}
\usepackage{tikz,tkz-euclide,pgfplots}
\usetikzlibrary{arrows,decorations}
\addtokomafont{section}{\centering}

\usepackage{enumitem}
\setlist{itemsep=-2.0pt}

\usepackage{upref}  
\usepackage{hyperref}
\hypersetup{colorlinks=true,
linktocpage=true,
linkcolor=dblue,
citecolor=dgreen,
urlcolor=dred,
pdfencoding=auto,
hypertexnames=false}
\makeatletter
\g@addto@macro\th@plain{
\thm@headfont{\bfseries\sffamily}
\thm@notefont{}}
\g@addto@macro\th@definition{
\thm@headfont{\bfseries\sffamily}
\thm@notefont{}}
\g@addto@macro\th@remark{
\thm@headfont{\bfseries\sffamily}
\thm@notefont{}}
\makeatother
\theoremstyle{plain}
\newtheorem{theorem}{Theorem}[section]
\newtheorem{proposition}[theorem]{Proposition}

\theoremstyle{definition}

\newtheorem{problem}[theorem]{Problem}
\newtheorem{assumption}[theorem]{Assumption}
\theoremstyle{remark}

\newtheorem{algorithm}[theorem]{Algorithm}

\usepackage{epsfig}
\usepackage[usenames,dvipsnames]{pstricks}
\usepackage{pstricks-add}
\usepackage{pst-grad}
\usepackage{pst-plot} 
\usepackage{pst-node} 
\usepackage{pst-eucl} 
\usepackage{pst-coil} 
\usepackage[extdef=true]{delimset}
\DeclareMathDelimiterSet{\scal}[2]{
\selectdelim[l]<{#1}
\mathpunct{}\selectdelim[p]|
{#2}\selectdelim[r]>}
\DeclareMathDelimiterSet{\EC}[2]{
\mathsf{E}\selectdelim[l]({#1}
\mathpunct{}\selectdelim[p]|
{#2}\selectdelim[r])}

\newcommand{\menge}[2]{\bigl\{{#1}\mid{#2}\bigr\}} 
\DeclareMathDelimiterSet{\Menge}[2]{\selectdelim[l]\{
{#1}\selectdelim[m]|{#2}\selectdelim[r]\}}

\makeatletter
\def\upintkern@{\mkern-7mu\mathchoice{\mkern-3.5mu}{}{}{}}
\def\upintdots@{\mathchoice{\mkern-4mu\@cdots\mkern-4mu}%
{{\cdotp}\mkern1.5mu{\cdotp}\mkern1.5mu{\cdotp}}%
{{\cdotp}\mkern1mu{\cdotp}\mkern1mu{\cdotp}}%
{{\cdotp}\mkern1mu{\cdotp}\mkern1mu{\cdotp}}}
\makeatother
\DeclareFontFamily{OMX}{mdbch}{}
\DeclareFontShape{OMX}{mdbch}{m}{n}{ <->s * [0.8]  mdbchr7v }{}
\DeclareFontShape{OMX}{mdbch}{b}{n}{ <->s * [0.8]  mdbchb7v }{}
\DeclareFontShape{OMX}{mdbch}{bx}{n}{<->ssub * mdbch/b/n}{}
\DeclareSymbolFont{uplargesymbols}{OMX}{mdbch}{m}{n}
\SetSymbolFont{uplargesymbols}{bold}{OMX}{mdbch}{b}{n}
\DeclareMathSymbol{\upintop}{\mathop}{uplargesymbols}{82}
\DeclareMathSymbol{\upointop}{\mathop}{uplargesymbols}{"48}
\makeatletter
\renewcommand{\int}{\DOTSI\upintop\ilimits@}
\renewcommand{\oint}{\DOTSI\upointop\ilimits@}
\makeatother

\newcommand{\bunder}[2][4]{\mathrlap{\mkern\the\numexpr#1/2mu\relax\underline{\phantom{\mathrm{#2}\mkern-#1mu}}}#2}
\newcommand{\RR}{\mathbb{R}}
\newcommand{\NN}{\mathbb{N}}

\newcommand{\AS}{A}
\newcommand{\BS}{B}

\newcommand{\nnn}{n\in\mathbb{N}}
\newcommand{\jjj}{j\in\mathbb{N}}
\newcommand{\iii}{\ensuremath{i\in I}}

\newcommand{\kkk}{\ensuremath{k\in K}}

\newcommand{\GG}{\ensuremath{\mathcal{G}}}
\newcommand{\HH}{\ensuremath{\mathcal{H}}}
\newcommand{\VV}{\ensuremath{\mathcal{V}}}
\newcommand{\GGG}{\ensuremath{\boldsymbol{\mathcal{G}}}}
\newcommand{\HHH}{\ensuremath{\boldsymbol{\mathcal{H}}}}

\newcommand{\pinf}{{+}\infty}

\newcommand{\zeroun}{\intv[o]{0}{1}}

\newcommand{\RP}{\intv[r]0{0}{\pinf}}
\newcommand{\RPP}{\intv[o]0{0}{\pinf}}

\newcommand{\emp}{\varnothing}

\newcommand{\Sum}{\displaystyle\sum}

\newcommand{\pushfwd}%
{\ensuremath{\mbox{\Large$\,\triangleright\,$}}}

\newcommand{\Id}{\mathsf{Id}}

\DeclareMathOperator{\gra}{gra}
\DeclareMathOperator{\zer}{zer}

\DeclareMathOperator{\proj}{proj}

\renewcommand{\leq}{\leqslant}
\renewcommand{\geq}{\geqslant}

\newcommand{\weakly}{\rightharpoonup}

\def\abstract{\noindent{\bfseries Abstract.} \ignorespaces}

\usepackage[auth-sc]{authblk}
\newcommand{\email}[1]{\href{mailto:#1}{\nolinkurl{#1}}}
\renewcommand*\Affilfont{\normalfont\normalsize}
\newcommand\affilcr{\protect\\ \protect\Affilfont}
\makeatletter
\renewcommand\AB@affilsepx{\protect\\[0.5em]}
\makeatother

\author[1]{Javier I. Madariaga}
\affil[1]{North Carolina State University
\affilcr
Edward P. Fitts Department of Industrial and Systems Engineering
\affilcr
Raleigh, NC 27695, USA
\affilcr
\email{jimadari@ncsu.edu}
}

\begin{document}

\title{Inexact Asynchronous Block-Iterative\\
Primal-Dual Decomposition Algorithm\\
for Monotone Inclusions}
\date{~}

\maketitle

\vskip -10mm

\thispagestyle{empty}
\begin{abstract} 
We propose an extension of the asynchronous block-iterative
primal-dual projective splitting algorithm, introduced by P. L.
Combettes and J. Eckstein in their 2018 {\em Math. Program.} paper,
that tolerates errors in resolvent evaluations.
\end{abstract}


\section{Problem formulation}
\label{sec:1}

The objective of this paper is to propose an extension of
the asynchronous block-iterative algorithm of \cite{MaPr18} for
solving the following multivariate primal-dual monotone inclusion
problem. 

\begin{problem}
\label{prob:2}
Let $m$ and $p$ be strictly positive integers, set
$I=\{1,\ldots,m\}$ and $K=\{1,\ldots,p\}$, and let $(\HH_i)_{i\in
I}$ and $(\GG_k)_{k\in K}$ be real Hilbert spaces. For every $i\in
I$ and $k\in K$, let $A_i\colon\HH_i\to 2^{\HH_i}$ and
$B_k\colon\GG_k\to 2^{\GG_k}$ be maximally monotone, let
$z^*_i\in\HH_i$, let $r_k\in\GG_k$, and let
$L_{ki}\colon\HH_i\to\GG_k$ be linear and bounded. Consider the
coupled inclusion problem
\begin{equation}
\label{prob:2p}
\text{find}\;\;(\overline{x}_i)_{i\in I}\in\bigoplus_{i\in I}\HH_i
\;\;\text{such that}\;\;(\forall i\in I)\quad
z^*_i\in A_i\overline{x}_i+\Sum_{k\in K}L_{ki}^*
\bigg(B_k\bigg(\Sum_{j\in I}L_{kj}\overline{x}_j-r_k\bigg)\bigg),
\end{equation}
its dual problem 
\begin{equation}
\label{prob:2d}
\text{find}\;\;(\overline{v}^*_k)_{k\in K}\in\bigoplus_{k\in K}
\GG_k\;\;\text{such that}\;\; 
(\forall k\in K)\;\; -r_k\in-\Sum_{i\in I}L_{ki}\bigg(A_i^{-1}
\bigg(z^*_i-\Sum_{l\in K}L_{li}^*\overline{v}^*_l\bigg)\bigg)
+B_k^{-1}\overline{v}^*_k,
\end{equation}
and the associated Kuhn--Tucker set
\begin{multline}
\label{prob:2k}
\boldsymbol{Z}=\bigg\{\big((\overline{x}_i)_{i\in I},
(\overline{v}^*_k)_{k\in K}\big)\;\bigg |\;
(\forall i\in I)\;\;\overline{x}_i\in\HH_i\;\;\text{and}\;\;
z^*_i-\sum_{k\in K}L_{ki}^*\overline{v}_k^*\in
A_i\overline{x}_i,\:\;\text{and}\\
(\forall k\in K)\;\;\overline{v}_k^*\in\GG_k\;\;\text{and}\;\;
\sum_{i\in I}L_{ki}\overline{x}_i-r_k\in B_k^{-1}\overline{v}_k^*
\bigg\}.
\end{multline}
The task is to find a point in $\boldsymbol{Z}$. The sets of
solutions to \eqref{prob:2p} and \eqref{prob:2d}
are denoted by $\mathscr{P}$ and $\mathscr{D}$, respectively.
\end{problem}

The algorithm introduced in \cite{MaPr18} to solve
Problem~\ref{prob:2} enjoys block selection, asynchronicity, and
the computational advantage of operating in a suitable closed
vector subspace that contains the solution set. In addition, as
mentioned in \cite[Remark~4]{MaPr18}, it allows relative errors in
the computations of the resolvents (see also \cite{Ecks17}). These
errors need not be summable but are instead controlled by a uniform
boundedness condition and relative inequalities that are hard to
verify in practice. In this paper, we instead consider additive
perturbations in the resolvent outputs whose norms are summable
over the iterations. Methods incorporating summable errors have
been proposed for simpler monotone inclusion problems; see, e.g.,
\cite{Siop13,Siim25,Sadd25,MaPa18,Ecks26,Ecks92,Ecks17b,Roc76a}.
This setting is particularly useful in the presence of subproblems
that allow us to obtain arbitrarily accurate approximations to the
resolvent values at every iteration without computing them exactly;
see, e.g., \cite{MaPa18,Ecks26,Ecks17b}. Thus, we propose a scheme
that uses approximate resolvent evaluations while preserving block
selection, asynchronicity, and the use of a suitable closed vector
subspace containing the solution set. The scheme is shown to
generate a sequence that converges weakly to a Kuhn--Tucker point.

\section{Analysis of a generic inclusion problem}
\label{sec:2}

{\bfseries Notation.}
We refer to \cite{Livre1} for standard notation and for background
on monotone operators and convex analysis. The scalar product of a
Hilbert space is denoted by $\scal{\cdot}{\cdot}$ and the
associated norm by $\norm{\cdot}$. Let $C$ be a nonempty closed
convex subset of a real Hilbert space $\HH$. The projection
operator onto $C$ is denoted by $\proj_C$. The symbols $\weakly$
and $\to$ denote weak and strong convergence, respectively. The
identity operator is denoted by $\Id$. The Hilbert direct sum of
two Hilbert spaces $\HH$ and $\GG$ is denoted by $\HH\oplus\GG$ and
the power set of $\HH$ by $2^{\HH}$. Given $A\colon\HH\to 2^{\HH}$,
the graph of $A$, its inverse, and its resolvent are denoted by
$\gra A$, $A^{-1}$, and $J_A=(\Id+A)^{-1}$, respectively. 

To analyze convergence via relaxed projections onto perturbations
of half-spaces containing the solution set, we adapt the stochastic
framework from \cite{Moco25}. Although originally established in
separable real Hilbert spaces, these results remain valid in
general Hilbert spaces in the deterministic setting. The main
properties are summarized below; we refer to
\cite[Theorem~3.6]{Moco25}, \cite[Section~11]{Acnu24}, and
\cite{Else01} for further details.

\begin{proposition}
\label{p:1}
Let $\HH$ be a real Hilbert space, let $Z$ be a nonempty closed
convex subset of $\HH$, and let ${x}_0\in\HH$. Iterate
\begin{equation}
\label{e:p1}
\begin{array}{l}
\text{for}\;n=0,1,\ldots\\
\left\lfloor
\begin{array}{l}
\text{take ${t}_n^*\in\HH$ and $\eta_n\in\RR$
such that $(\forall{z}\in{Z})\;\;
\scal{{z}}{\theta_n{t}_n^*}\leq\theta_n\eta_n
+\varepsilon_n(z)$, where}\\ 
\qquad\varepsilon_n(z)\in\RP\quad\text{and}
\quad\theta_n=
\begin{cases}
\dfrac{\scal{{x}_n}{{t}_n^*}
-\eta_n}{\norm{{t}_n^*}^2},
&\quad\text{if}\;{t}_n^*\neq 0\;\text{and}\;\scal{{x}_n}{{t}_n^*}
>\eta_n;\\
0,&\quad\text{otherwise}
\end{cases}\\
{d}_n=\theta_n{t}_n^*\\
\lambda_n\in\left]0,2\right[\\
{x}_{n+1}={x}_n-\lambda_n{d}_n.
\end{array}
\right.\\
\end{array}
\end{equation}
Then the following hold:
\begin{enumerate}
\item
\label{p:1i}
$(\forall{z}\in{Z})(\forall n\in\NN)$ $\|{x}_{n+1}-{z}\|^2\leq
\|{x}_n-{z}\|^2+2\lambda_n\varepsilon_n(z)$.
\item
Suppose that, for every $z\in Z$,
$\sum_{\nnn}\lambda_n\varepsilon_n(z)<\pinf$.
Then the following are satisfied:
\begin{enumerate}
\item
\label{p:5i}
$({x_n})_{\nnn}$ is bounded.
\item
\label{p:5ii}
Suppose that $\inf_{\nnn}(\lambda_n(2-\lambda_n))>0$.
Then $\sum_{\nnn}{\norm{x_{n+1}-x_n}^2}<\pinf$.
\item
\label{p:1iii}
Suppose that, for every ${x}\in\HH$ and every strictly increasing
sequence $(k_n)_{n\in\NN}$ in $\NN$, ${x}_{k_n}\weakly{x}$
$\Rightarrow$ ${x}\in{Z}$. Then $({x}_n)_{n\in\NN}$ converges
weakly to a point in ${Z}$.
\end{enumerate}
\end{enumerate}
\end{proposition}

We apply the scheme of Proposition~\ref{p:1} to the following
monotone inclusion problem.

\begin{problem}
\label{prob:19}
Let $\HH$ be a real Hilbert space and let $W\colon\HH\to 2^{\HH}$
be maximally monotone such that $Z=\zer(W)\neq\emp$. The task is to
\begin{equation}
\text{find}\;x\in\HH\;\;\text{such that}\;\;{0}\in W x.
\end{equation}
\end{problem}

\begin{theorem}
\label{t:5}
Consider the setting of Problem~\ref{prob:19} and let $\VV$ be a
closed vector subspace of $\HH$ such that $Z\subset\VV$. Let
$x_{0}\in\VV$ and let $\varepsilon\in\zeroun$.
Iterate 
\begin{equation}
\label{e:t5}
\begin{array}{l}
\text{for}\;n=0,1,\ldots\\
\left\lfloor
\begin{array}{l}
\text{let}\;
\{w_n,s_n^*,e_n,e_n^*\}\subset\HH\;
\text{be such that}\;
\brk1{w_n+e_n,s_n^*+e_n^*}\in\gra W\\
t_n^*=\proj_{\VV}s_n^*\\
\nu_n\in\RP\\
\Delta_n=\scal{x_n-w_n}{s_n^*}-\nu_n\\
\theta_n=
\begin{cases}
\dfrac{\Delta_n}{\norm{t_n^*}^2},&\quad\text{if}\;\;
t_n^*\neq 0\;\text{and}\;\Delta_n>0;\\
0,&\quad\text{otherwise}
\end{cases}\\
d_n=\theta_nt_n^*\\
\lambda_n\in\left[\varepsilon,2-\varepsilon\right]\\
x_{n+1}=x_n-\lambda_nd_n.
\end{array}
\right.\\
\end{array}
\end{equation}
For every $\nnn$ and every $z\in Z$, set \begin{equation}
\label{e:GBeps}
\varepsilon_n(z)
=\max\brk[c]3{0,\theta_n\brk2{\scal1{w_n-z}{e_n^*}
+\scal1{e_n}{s_n^*}+\scal1{e_n}{e_n^*}}}.
\end{equation}
Then the following hold:
\begin{enumerate}
\item
\label{t:50}
Let $\nnn$ and $z\in Z$. Then 
\begin{equation}
\label{e:110}
\scal1{{z}}{\theta_nt_n^*}
\leq\theta_n\scal{w_n}{s_n^*} 
+\theta_n\nu_n+\varepsilon_n(z).
\end{equation}
\item
\label{t:5i+}
Let $\nnn$ and $z\in Z$. Then $\norm{x_{n+1}-z}^2\leq
\norm{x_n-z}^2+2\lambda_n\varepsilon_n(z)$.
\item
Suppose that, for every $z\in Z$,
$\sum_{\nnn}\varepsilon_n(z)<\pinf$.
Then the following are satisfied:
\begin{enumerate}
\item
\label{t:5i}
$({x_n})_{\nnn}$ is bounded.
\item
\label{t:5ii}
$\sum_{\nnn}{\norm{x_{n+1}-x_n}^2}<\pinf$.
\item
\label{t:5iv}
Suppose that
$x_n-w_n-e_n\weakly{0}$ and $s_n^*+e_n^*\to{0}$. Then
$(x_n)_{\nnn}$ converges weakly to a
point in $Z$. 
\end{enumerate}
\end{enumerate}
\end{theorem}
\begin{proof}
Since $x_0\in\VV$ and, for every $\nnn$, $d_n=\theta_n
t_n^*\in\VV$, it follows by induction that $(\forall\nnn)$
$x_n\in\VV$.

\ref{t:50}:
The monotonicity of $W$ yields
\begin{equation}
\scal1{z-w_n-e_n}{s_n^*+e_n^*} 
\leq 0
\leq\nu_n.
\end{equation}
Since $z\in\VV$, we obtain
\begin{equation}
\label{e:111}
\scal1{z}{t_n^*}=\scal1{z}{s_n^*}\leq\scal1{w_n}{s_n^*}
+\nu_n+\scal1{w_n-z}{e_n^*}
+\scal1{e_n}{s_n^*}+\scal1{e_n}{e_n^*}.
\end{equation}
Since $\theta_n\geq 0$, we obtain \eqref{e:110}.

\ref{t:5i+}: By setting $\eta_n=\scal{w_n}{s_n^*}+\nu_n$ and noting
that $\scal{x_n}{s_n^*}=\scal{x_n}{t_n^*}$, we deduce from
Proposition~\ref{p:1}\ref{p:1i} that the inequality holds.

\ref{t:5i}--\ref{t:5ii}: These follow from
Proposition~\ref{p:1}\ref{p:5i}--\ref{p:5ii}.

\ref{t:5iv}: Let $x\in\HH$ be such that there exists a strictly
increasing sequence in $\NN$, say $(k_n)_{\nnn}$, such that 
$x_{k_n}\weakly x$. Then
\begin{equation}
\label{e:cuz1}
w_{k_n}+e_{k_n}=x_{k_n}-\brk1{x_{k_n}-w_{k_n}-e_{k_n}}\weakly x
\end{equation}
Further,
\begin{equation}
\label{e:cuz3}
(\forall\nnn)\quad
\brk1{w_{k_n}+e_{k_n},s_{k_n}^*+e_{k_n}^*}\in\gra W.
\end{equation}
Since $W$ is maximally monotone, we conclude by
\cite[Proposition~20.38(ii)]{Livre1} that $x\in\zer{W}=Z$. The
conclusion follows from Proposition~\ref{p:1}\ref{p:1iii}.
\end{proof}

\section{Proposed scheme}
\label{sec:3}

Let $\HHH=\bigoplus_{\iii}\HH_i$ and $\GGG=\bigoplus_{\kkk}\GG_k$.
To embed Problem~\ref{prob:2} into Problem~\ref{prob:19}, define
the Kuhn--Tucker operator 
\begin{equation}
\label{e:179}
{\bunder{\boldsymbol{W}}}\colon\HHH\oplus\GGG\to 
2^{\HHH\oplus\GGG}\colon
(\boldsymbol{x},\boldsymbol{v}^*)
\mapsto\brk4{
\bigtimes_{\iii}\bigg(\AS_{i}x_{i}-z_i^*
+\sum_{\kkk}L^*_{ki}v^*_{k}\bigg),
\bigtimes_{\kkk}\brk3{\BS_{k}^{-1}v^*_{k}+r_k-
\sum_{\iii}L_{ki}x_{i}}~}
\end{equation}
As shown in \cite[Lemma~9.7]{Acnu24}, $\bunder{\boldsymbol{W}}$ is
maximally monotone and, by its definition,
$\zer\bunder{\boldsymbol{W}}=\boldsymbol{Z}
\subset\mathscr{P}\times\mathscr{D}$. We apply Theorem~\ref{t:5} to
this setting, for which we require the following assumptions. 

\begin{assumption}\
\label{a:2}
\begin{enumerate}
\item
${I}$ and ${K}$ are nonempty finite sets and
$N\in\NN\smallsetminus\{0\}$. $(I_n)_{\nnn}$ are
nonempty subsets of ${I}$ and $(K_n)_{\nnn}$ are nonempty
subsets of ${K}$ satisfying $I_0={I}$, $K_0={K}$, and
\begin{equation}
\label{e:2393+}
\quad(\forall\nnn)\;\;
\begin{cases}
\displaystyle(\forall\iii)\;\;i\in
\bigcup_{j=n}^{n+N-1}I_{j}\\
\displaystyle(\forall\kkk)\;\;k\in
\bigcup_{j=n}^{n+N-1}K_{j}.
\end{cases}
\end{equation}
\item
$D$ is a positive integer and, for every $i\in I$ and every
$k\in K$, $(c_{i}(n))_{\nnn}$ and $(d_{k}(n))_{\nnn}$ are
sequences in $\NN$ such that
\begin{equation}
\label{e:2394+}
\quad(\forall\nnn)\;\;
\brk3{\displaystyle(\forall\iii)\;\;
n-D\leq c_{i}(n)\leq n\quad\text{and}\quad
\displaystyle(\forall\kkk)\;\;
n-D\leq d_{k}(n)\leq n}.
\end{equation}
\item
For every $\iii$ and every $\kkk$, $(e_{i,n})_{\nnn}$ is a sequence
in $\HH_i$ and $(f_{k,n})_{\nnn}$ is a sequence in $\GG_k$
satisfying
\begin{equation}
\sum_{\nnn}\norm{e_{i,n}}<\pinf\;
\text{and}\;
\sum_{\nnn} \norm{f_{k,n}}<\pinf.
\end{equation}
\end{enumerate}
\end{assumption}

In the first condition, every index in $I$ and every index in $K$
occurs in at least one active set during any window of $N$
consecutive
iterations. The second condition permits asynchronous updates with
delays of at most $D$ iterations. The third condition allows
additive errors in the resolvent evaluations without imposing a
pointwise relative error test. Their absolute summability ensures,
in particular, that these perturbations tend to zero and that their
accumulated effect can be controlled in the convergence estimates.
We now describe the proposed primal–dual algorithm. The proof is
inspired by that of \cite[Theorem~5.6]{Sadd25}, adapted to a
deterministic setting that incorporates all the features discussed
in Section~\ref{sec:1}.

\newpage
\begin{algorithm}
\label{algo:7}
Consider the setting of Problem~\ref{prob:2}, suppose that
Assumption~\ref{a:2} is in force, and let $\boldsymbol{\VV}$ be a
closed vector subspace of $\HHH\oplus\GGG$ such that
$\boldsymbol{Z}\subset\boldsymbol{\VV}$. Let
$\varepsilon\in\zeroun$, let $\beta\in\RPP$, let
$(\lambda_n)_{\nnn}$ be a sequence in
$\left[\varepsilon,2-\varepsilon\right]$, and let
$((x_{i,0})_{\iii},(v_{k,0}^*)_{\kkk})\in\boldsymbol{\VV}$. Iterate
\begin{equation}
\label{e:long7}
\begin{array}{l}
\text{for}\;n=0,1,\ldots\\
\left\lfloor
\begin{array}{l}
\text{for every}\;i\in I_n\\
\left\lfloor
\begin{array}{l}
\gamma_{i,n}\in\left[\varepsilon,1/\varepsilon\right];\\
l_{i,n}^*=\sum_{\kkk}L_{ki}^*v_{k,c_i(n)}^*;\\
a_{i,n}=J_{\gamma_{i,n}\AS_{i}}\big(
x_{i,c_i(n)}+\gamma_{i,n}\brk{z_i^*-l_{i,n}^*}\big)
+e_{i,n}^{};\\
a_{i,n}^*=\gamma_{i,n}^{-1}\big(x_{i,c_i(n)}
-a_{i,n}\big)-l_{i,n}^*;
\end{array}
\right.\\
\text{for every}\;i\in{I}\smallsetminus I_n\\
\left\lfloor
\begin{array}{l}
\gamma_{i,n}=\gamma_{i,n-1};\;
l_{i,n}^*=l_{i,n-1}^*;\;
a_{i,n}=a_{i,n-1};\;
a_{i,n}^*=a_{i,n-1}^*;
\end{array}
\right.\\
\text{for every}\;k\in K_n\\
\left\lfloor
\begin{array}{l}
\mu_{k,n}\in\left[\varepsilon,1/\varepsilon\right];\\
l_{k,n}=\sum_{\iii}L_{ki}x_{i,d_k(n)};\\
b_{k,n}=r_k+J_{\mu_{k,n}\BS_{k}}
\big(l_{k,n}+\mu_{k,n}v_{k,d_k(n)}^*-r_k\big)+f_{k,n}^{};\\
b_{k,n}^*=v_{k,d_k(n)}^*+\mu_{k,n}^{-1}\big(l_{k,n}
-b_{k,n}\big);
\end{array}
\right.\\
\text{for every}\;k\in{K}\smallsetminus K_n\\
\left\lfloor
\begin{array}{l}
\mu_{k,n}=\mu_{k,n-1};\;
l_{k,n}=l_{k,n-1};\;
b_{k,n}=b_{k,n-1};\;
b_{k,n}^*=b_{k,n-1}^*;
\end{array}
\right.\\[1mm]
\brk1{(s_{i,n}^*)_{\iii},(s_{k,n})_{\kkk}}
=\brk1{(a_{i,n}^*+\sum_{\kkk}L_{ki}^*b_{k,n}^*)_{\iii},
(b_{k,n}-\sum_{\iii}L_{ki}a_{i,n})_{\kkk}};\\
\brk1{(t_{i,n}^*)_{\iii},(t_{k,n})_{\kkk}}
=\proj_{\boldsymbol{\VV}}\brk1{(s_{i,n}^*)_{\iii},
(s_{k,n})_{\kkk}};\\
\zeta_n=
\sum_{\iii}\scal{x_{i,n}-a_{i,n}}{s_{i,n}^*}
+\sum_{\kkk}\scal{v_{k,n}^*-b_{k,n}^*}{s_{k,n}};\\[2mm]
\theta_n=
\begin{cases}
\min\brk[c]4{\beta,\dfrac{\max\brk[c]1{0,\zeta_n}}
{\sum_{\iii}\norm{t_{i,n}^*}^2
+\sum_{\kkk}\norm{t_{k,n}}^2}},&\text{if}\;
\sum_{\iii}\norm{t_{i,n}^*}^2
+\sum_{\kkk}\norm{t_{k,n}}^2\neq 0\\
0,&\text{otherwise;}
\end{cases}\\
\text{for every}\;i\in{I}\\
\left\lfloor
\begin{array}{l}
x_{i,n+1}=x_{i,n}-\lambda_n\theta_nt_{i,n}^*;
\end{array}
\right.\\[1mm]
\text{for every}\;k\in{K}\\
\left\lfloor
\begin{array}{l}
v_{k,n+1}^*=v_{k,n}^*-\lambda_n\theta_nt_{k,n}.
\end{array}
\right.\\[1mm]
\end{array}
\right.
\end{array}
\end{equation}
\end{algorithm}

\begin{theorem}
\label{t:7}
Consider the setting of Algorithm~\ref{algo:7} and suppose that
$\boldsymbol{Z}\neq\emp$. Then the following hold:
\begin{enumerate}
\item
\label{t:7i}
Let $i\in{I}$. Then $\sum_{\nnn}\|x_{i,n+1}-x_{i,n}\|^2<\pinf$.
\item
\label{t:7ii}
Let $k\in{K}$. Then $\sum_{\nnn}\|v_{k,n+1}^*-v_{k,n}^*\|^2<\pinf$.
\item
\label{t:7iii-}
Let $i\in{I}$ and $k\in{K}$. Then
$x_{i,n}-a_{i,n}\to 0$ and
$v_{k,n}^*-b_{k,n}^*\to 0$.
\item
\label{t:7iii}
There exists
$(\overline{\boldsymbol{x}},\overline{\boldsymbol{v}}^*)
\in\boldsymbol{Z}\subset\mathscr{P}\times\mathscr{D}$ such that,
for every $i\in{I}$ and every $k\in{K}$,
$x_{i,n}\weakly\overline{x}_{i}$ and
$v_{k,n}^*\weakly\overline{v}_{k}^*$.
\end{enumerate}
\end{theorem}
\begin{proof}
Define, for every $\nnn$,
\begin{equation}
\label{e:activ}
\begin{cases}
(\forall\iii)\quad
\overline{\vartheta}_{i}(n)=\max\menge{\jjj}{j\leq n
\;\:\text{and}\;\:i\in I_{j}},\;
\vartheta_{i}(n)=c_{i}\brk1{\overline{\vartheta}_{i}(n)},
\;\text{and}\;\overline{e}_{i,n}=e_{i,\overline{\vartheta}_i(n)};\\
(\forall\kkk)\quad
\overline{\varrho}_{k}(n)=\max\menge{\jjj}{j\leq n
\;\:\text{and}\;\:k\in K_{j}},\;
\varrho_{k}(n)=d_{k}\brk1{\overline{\varrho}_{k}(n)},\;
\text{and}\;\overline{f}_{k,n}=f_{k,\overline{\varrho}_k(n)}.
\end{cases}
\end{equation}
It follows from the assumptions that, for every $\iii$ and every
$\kkk$,
$\sum_{\nnn}\norm{\overline{e}_{i,n}}\leq
N\sum_{\nnn}\norm{e_{i,n}}<\pinf$ and
$\sum_{\nnn}\norm{\overline{f}_{k,n}}\leq
N\sum_{\nnn}\norm{f_{k,n}}<\pinf$. 
Further, we deduce from
\eqref{e:long7} that, for every $\nnn$, every $i\in{I}$, and every
$k\in{K}$,
\begin{equation}
\label{e:fr}
\begin{cases}
a_{i,n}=a_{i,\overline{\vartheta}_{i}(n)};\;
a_{i,n}^*=a_{i,\overline{\vartheta}_{i}(n)}^*;\;
l_{i,n}^*=\Sum_{\kkk}L_{ki}^*
v_{k,\vartheta_{i}(n)}^*;\\
b_{k,n}=b_{k,\overline{\varrho}_{k}(n)};\;
b_{k,n}^*=b_{k,\overline{\varrho}_{k}(n)}^*;\;
l_{k,n}=\Sum_{\iii}L_{ki}x_{i,\varrho_{k}(n)}.
\end{cases}
\end{equation}
To match the notation of Theorem~\ref{t:5}, we set
\begin{equation}
\label{e:6var}
(\forall\nnn)\quad
\begin{cases}
\bunder{\boldsymbol{x}}_n
=\brk1{(x_{i,n})_{\iii},(v_{k,n}^*)_{\kkk}};\\
\bunder{\boldsymbol{w}}_n
=\brk1{(a_{i,n})_{\iii},(b_{k,n}^*)_{\kkk}};\\
\bunder{\boldsymbol{s}}_n^*
=\brk1{(s_{i,n}^*)_{\iii},(s_{k,n})_{\kkk}};\\
\bunder{\boldsymbol{t}}_n^*
=\brk1{(t_{i,n}^*)_{\iii},(t_{k,n})_{\kkk}};\\
\bunder{\boldsymbol{e}}_n
=\brk1{(-\overline{e}_{i,n})_{\iii},
(\mu_{k,n}^{-1}\overline{f}_{k,n})_{\kkk}};\\[1mm]
\bunder{\boldsymbol{e}}_n^*
=\brk3{\brk3{\gamma_{i,n}^{-1}\overline{e}_{i,n}
+\sum_{\kkk}\mu_{k,n}^{-1}
L_{ki}^*\overline{f}_{k,n}}_{\iii},
\brk3{-\overline{f}_{k,n}
+\sum_{\iii}L_{ki}\overline{e}_{i,n}}_{\kkk}}.
\end{cases}
\end{equation}
Let us show that \eqref{e:6var} and \eqref{e:long7} correspond to a
realization of \eqref{e:t5} in $\HHH\oplus\GGG$, with operator
$\bunder{\boldsymbol{W}}$ as in \eqref{e:179}. Let $\nnn$, let
$i\in{I}$, and let $k\in{K}$. Then \eqref{e:long7} and
\cite[Proposition~23.2(ii)]{Livre1} yield 
\begin{equation}
\label{e:6gr}
a_{i,n}^*+z_i^*+\gamma_{i,n}^{-1}\overline{e}_{i,n}
\in\AS_{i}\brk1{a_{i,n}-\overline{e}_{i,n}}
\quad\text{and}\quad
b_{k,n}-r_k-\overline{f}_{k,n}\in\BS_{k}^{-1}\brk1{b_{k,n}^*
+\mu_{k,n}^{-1}\overline{f}_{k,n}}.
\end{equation}
Combining \eqref{e:6gr} with \eqref{e:179} and \eqref{e:long7}
yields
$\brk{\bunder{\boldsymbol{w}}_n+\bunder{\boldsymbol{e}}_n,
\bunder{\boldsymbol{s}}_n^*+\bunder{\boldsymbol{e}}_n^*}
\in\gra\bunder{\boldsymbol{W}}$. Now set
\begin{equation}
\begin{cases}
\nu_n=\max\brk[c]1{0,
\zeta_n-\beta\norm{\bunder{\boldsymbol{t}}_n^*}^2};\\
\Delta_n=\scal{\bunder{\boldsymbol{x}}_n-\bunder{\boldsymbol{w}}_n}
{\bunder{\boldsymbol{s}}_n^*}-\nu_n.
\end{cases}
\end{equation}
Then $\nu_n\in\RP$ and $\Delta_n
=\min\brk[c]1{\zeta_n,\beta\norm{\bunder{\boldsymbol{t}}_n^*}^2}$.
Hence, if $\bunder{\boldsymbol{t}}_n^*\neq 0$, then 
\begin{equation}
\theta_n=\min\brk[c]3{\beta,\dfrac{\max\brk[c]{0,\zeta_n}}
{\norm{\bunder{\boldsymbol{t}}_n^*}^2}}
=\dfrac{\max\brk[c]{0,\Delta_n}}
{\norm{\bunder{\boldsymbol{t}}_n^*}^2}.
\end{equation}
On the other hand, if $\bunder{\boldsymbol{t}}_n^*=0$, then
$\theta_n=0$ and $\Delta_n=\min\brk[c]{\zeta_n,0}\leq 0$.
Altogether, we note that \eqref{e:long7} is a realization of
\eqref{e:t5} and, therefore, we appeal to Theorem~\ref{t:5} to
study its asymptotic behavior. Thus, let us show that, for every
$\bunder{\boldsymbol{z}}\in\zer\bunder{\boldsymbol{W}}$,
$\sum_{\nnn}\varepsilon_n(\bunder{\boldsymbol{z}})<\pinf$. To this
end, fix $\bunder{\boldsymbol{z}}
=(\overline{\boldsymbol{x}},\overline{\boldsymbol{v}}^*)
\in\zer\bunder{\boldsymbol{W}}$.
Then \eqref{e:179} and 
\cite[Proposition~23.2(ii)]{Livre1} yield, for every
$\gamma\in\RPP$ and every $\mu\in\RPP$,
\begin{equation}
\label{e:6zfix}
\begin{cases}
(\forall\iii)\quad
\overline{x}_{i}=J_{\gamma\AS_{i}}
\brk3{\overline{x}_{i}+\gamma\brk3{z_i^*-\Sum_{\kkk}
L_{ki}^*\overline{v}_{k}^*}},\\[1mm]
(\forall\kkk)\quad
\Sum_{\iii}L_{ki}
\overline{x}_{i}=r_k+J_{\mu\BS_{k}}
\brk3{\Sum_{\iii}L_{ki}
\overline{x}_{i}+\mu\overline{v}_{k}^*-r_k}.
\end{cases}
\end{equation}
Now define
\begin{equation}
\label{e:L2}
\boldsymbol{L}\colon\HHH\to\GGG\colon\boldsymbol{x}\mapsto
\brk3{\sum_{\iii}L_{ki}x_{i}}_{\kkk},\;\;
\text{with adjoint}\;\;
\boldsymbol{L}^*\colon\GGG\to\HHH\colon\boldsymbol{v}^*
\mapsto\brk3{\sum_{\kkk}L_{ki}^*{v}^*_{k}}_{\iii},
\end{equation}
$\delta=(\sum_{\iii}\sum_{\kkk}\norm{L_{ki}}^2)^{1/2}$, and let
$\nnn$. Then $\norm{\boldsymbol{L}}\leq\delta$ and
$\norm{\boldsymbol{L}^*}\leq\delta$. Moreover, by invoking
the nonexpansiveness of the resolvents, we deduce from
\eqref{e:long7} and \eqref{e:6zfix} that
\begin{equation}
\label{e:6ba}
\begin{cases}
(\forall\iii)\quad
\norm1{a_{i,n}-\overline{x}_{i}}
\leq\norm{\overline{e}_{i,n}}
+\dfrac{1+\delta}{\varepsilon}
\displaystyle\max_{0\leq j\leq n}\norm1{\bunder{\boldsymbol{x}}_{j}
-\bunder{\boldsymbol{z}}},\\
(\forall\kkk)\quad
\norm{b_{k,n}-\sum_{\iii}L_{ki}
\overline{x}_{i}}
\leq\norm{\overline{f}_{k,n}}
+\dfrac{1+\delta}{\varepsilon}
\displaystyle\max_{0\leq j\leq n}\norm1{\bunder{\boldsymbol{x}}_{j}
-\bunder{\boldsymbol{z}}}.
\end{cases}
\end{equation}
Furthermore, \eqref{e:long7} and \eqref{e:fr} yield
\begin{equation}
\label{e:ex}
\begin{cases}
(\forall\iii)\quad
s_{i,n}^*=\gamma_{i,n}^{-1}
\brk{x_{i,\vartheta_i(n)}-a_{i,n}}
-\sum_{\kkk}L_{ki}^*
\brk{v_{k,\vartheta_{i}(n)}^*-b_{k,n}^*}\\
(\forall\kkk)\quad
s_{k,n}=\brk{b_{k,n}-\sum_{\iii}L_{ki}
\overline{x}_{i}}
-\sum_{\iii}L_{ki}
\brk{a_{i,n}-\overline{x}_{i}}
\end{cases}
\end{equation}
Using \eqref{e:long7}, \eqref{e:ex}, \eqref{e:6ba}, and
\eqref{e:6var}, and defining
$\tau_n=\sum_{\iii}\norm{\overline{e}_{i,n}}
+\sum_{\kkk}\norm{\overline{f}_{k,n}}$, we deduce that there
exists $\xi\in\RPP$ such that
\begin{equation}
\label{e:6bdd}
(\forall\nnn)\quad
\begin{cases}
\norm{\bunder{\boldsymbol{t}}_n^*}
\leq\norm{\bunder{\boldsymbol{s}}_n^*},\\
\norm{\bunder{\boldsymbol{e}}_n}+\norm{\bunder{\boldsymbol{e}}_n^*}
\leq\xi\tau_n,\\
\norm{\bunder{\boldsymbol{w}}_n-\bunder{\boldsymbol{z}}}
+\norm{\bunder{\boldsymbol{s}}_n^*}
\leq\xi\displaystyle
\brk2{\max_{0\leq j\leq n}\norm1{\bunder{\boldsymbol{x}}_{j}
-\bunder{\boldsymbol{z}}}+\tau_n}.
\end{cases}
\end{equation}
Thus, it follows from \eqref{e:6bdd} and the inequality
$\theta_n\leq\beta$ that there exists
$\kappa\in\left[1,\pinf\right[$ satisfying
\begin{equation}
\label{e:6epsA}
\varepsilon_n(\bunder{\boldsymbol{z}})
\leq\kappa\brk2{\max_{0\leq j\leq n}
\norm1{\bunder{\boldsymbol{x}}_{j}
-\bunder{\boldsymbol{z}}}+\tau_n}\tau_n.
\end{equation}
On the other hand, Theorem~\ref{t:5}\ref{t:5i+} yields, for
every $\nnn$,
\begin{equation}
\max_{0\leq j\leq n+1}\norm{\bunder{\boldsymbol{x}}_{j}
-\bunder{\boldsymbol{z}}}^2
\leq\max_{0\leq j\leq n}\norm{\bunder{\boldsymbol{x}}_{j}
-\bunder{\boldsymbol{z}}}^2
+4\kappa\brk2{\max_{0\leq j\leq n}
\norm1{\bunder{\boldsymbol{x}}_{j}
-\bunder{\boldsymbol{z}}}+\tau_n}\tau_n
\leq\brk2{\max_{0\leq j\leq n}
\norm1{\bunder{\boldsymbol{x}}_{j}
-\bunder{\boldsymbol{z}}}+4\kappa\tau_n}^2.
\label{e:qf}
\end{equation}
By taking square roots and applying \cite[Lemma~5.31]{Livre1}, we
deduce that $(\max_{0\leq j\leq n}\norm{\bunder{\boldsymbol{x}}_{j}
-\bunder{\boldsymbol{z}}})_{\nnn}$ is bounded and,
therefore, it follows from \eqref{e:6epsA} that
$\sum_{\nnn}\varepsilon_n(\bunder{\boldsymbol{z}})<
\pinf$.
Hence, Theorem~\ref{t:5}\ref{t:5ii} asserts that
\begin{equation}
\label{e:4932+}
\sum_{\nnn}\|\bunder{\boldsymbol{x}}_{n+1}
-\bunder{\boldsymbol{x}}_n\|^2<\pinf.
\end{equation}

\ref{t:7i}--\ref{t:7ii}: These follow from \eqref{e:4932+} and
\eqref{e:6var}.

\ref{t:7iii-}--\ref{t:7iii}: For every $\nnn$, $\iii$, and every
$\kkk$, $n-\vartheta_i(n)\leq N+D$ and $n-\varrho_k(n)\leq N+D$.
Thus, it follows from \eqref{e:4932+} that
\begin{equation}
\label{e:pconver}
(\forall\iii)(\forall\kkk)\quad
\bunder{\boldsymbol{x}}_{\vartheta_{i}(n)}
-\bunder{\boldsymbol{x}}_n\to\bunder{\boldsymbol{0}}
\quad\text{and}\quad
\bunder{\boldsymbol{x}}_{\varrho_{k}(n)}
-\bunder{\boldsymbol{x}}_n\to\bunder{\boldsymbol{0}}.
\end{equation}
In addition, by \eqref{e:6ba} and \eqref{e:6bdd}, the boundedness
of $(\bunder{\boldsymbol{x}}_n)_{\nnn}$ ensures that
$({\bunder{\boldsymbol{s}}_n^*})_{\nnn}$,
$(x_{i,n}-a_{i,n})_{\nnn}$, and $(v_{k,n}^*-b_{k,n}^*)_{\nnn}$ are
bounded. Now let $\nnn$. We obtain from \eqref{e:ex},
\eqref{e:long7} and \eqref{e:fr} that
\begin{equation}
\label{e:sform}
(\forall\kkk)\quad
s_{k,n}=\Sum_{\iii}L_{ki}
\brk1{x_{i,\varrho_{k}(n)}-a_{i,n}}
+\mu_{k,n}\brk1{v_{k,\varrho_{k}(n)}^*-b_{k,n}^*}.
\end{equation}
By inserting \eqref{e:ex} and \eqref{e:sform} into the definition of
$\zeta_n$ in \eqref{e:long7}, we obtain
\begin{align}
\label{e:zexp}
\zeta_n
&=\Sum_{\iii}\gamma_{i,n}^{-1}\norm1{x_{i,n}-a_{i,n}}^2
+\Sum_{\kkk}\mu_{k,n}\norm1{v_{k,n}^*-b_{k,n}^*}^2
\nonumber\\
&\qquad+\Sum_{\iii}\scal3{x_{i,n}-a_{i,n}}{\gamma_{i,n}^{-1}
\brk1{x_{i,\vartheta_{i}(n)}-x_{i,n}}
-\Sum_{\kkk}L_{ki}^*\brk1{v_{k,\vartheta_{i}(n)}^*-v_{k,n}^*}}
\nonumber\\
&\qquad+\Sum_{\kkk}\scal3{v_{k,n}^*-b_{k,n}^*}
{\Sum_{\iii}L_{ki}\brk1{x_{i,\varrho_{k}(n)}-x_{i,n}}
+\mu_{k,n}\brk1{v_{k,\varrho_{k}(n)}^*-v_{k,n}^*}}.
\end{align}
Hence, since $\gamma_{i,n}^{-1}\geq\varepsilon$,
$\mu_{k,n}\geq\varepsilon$, $\gamma_{i,n}^{-1}\leq 1/\varepsilon$,
$\mu_{k,n}\leq 1/\varepsilon$, and the sequences
$(x_{i,n}-a_{i,n})_{\nnn}$ and $(v_{k,n}^*-b_{k,n}^*)_{\nnn}$ are
bounded, there exists $\eta\in\RPP$ such that
\begin{equation}
\label{e:Del2}
(\forall\nnn)\quad
\zeta_n\geq\varepsilon\brk3{\Sum_{\iii}\norm1{x_{i,n}-a_{i,n}}^2
+\Sum_{\kkk}\norm1{v_{k,n}^*-b_{k,n}^*}^2}
-\eta\brk3{\Sum_{\iii}
\norm1{\bunder{\boldsymbol{x}}_{\vartheta_{i}(n)}
-\bunder{\boldsymbol{x}}_n}
+\Sum_{\kkk}\norm1{\bunder{\boldsymbol{x}}_{\varrho_{k}(n)}
-\bunder{\boldsymbol{x}}_n}}.
\end{equation}
Let us show that $\varlimsup\zeta_n\leq 0$. For every $\nnn$, set 
$\omega_n=\scal{\bunder{\boldsymbol{w}}_n-\bunder{\boldsymbol{z}}}
{\bunder{\boldsymbol{e}}_n^*}
+\scal{\bunder{\boldsymbol{e}}_n}{\bunder{\boldsymbol{s}}_n^*}
+\scal{\bunder{\boldsymbol{e}}_n}{\bunder{\boldsymbol{e}}_n^*}$.
By the boundedness of $(\bunder{\boldsymbol{x}}_n)_{\nnn}$ and
\eqref{e:6bdd}, we obtain that
$\sup_{\nnn}\norm{\bunder{\boldsymbol{x}}_n
-\bunder{\boldsymbol{z}}}<\pinf$,
$\sup_{\nnn}\norm{\bunder{\boldsymbol{t}}_n^*}<\pinf$, and
$\omega_n\to 0$. Further, fix $\nnn$ and note that the monotonicity
of $\bunder{\boldsymbol{W}}$ yields
\begin{equation}
\label{e:zK}
\zeta_n=\scal{\bunder{\boldsymbol{x}}_n-\bunder{\boldsymbol{z}}}
{\bunder{\boldsymbol{t}}_n^*}
+\scal{\bunder{\boldsymbol{z}}-\bunder{\boldsymbol{w}}_n}
{\bunder{\boldsymbol{s}}_n^*}
\leq\sup_{j\in\NN}
\norm{\bunder{\boldsymbol{x}}_j-\bunder{\boldsymbol{z}}}
\norm{\bunder{\boldsymbol{t}}_n^*}+\omega_n.
\end{equation} 
We have four cases:
\begin{itemize}
\item
If $\bunder{\boldsymbol{t}}_n^*=0$, then \eqref{e:zK} yields
$\zeta_n\leq\omega_n$. 
\item
If $\bunder{\boldsymbol{t}}_n^*\neq 0$ and $0<\zeta_n\leq
\beta\norm{\bunder{\boldsymbol{t}}_n^*}^2$, then
$\theta_n=\zeta_n/\norm{\bunder{\boldsymbol{t}}_n^*}^2$ and
\begin{equation}
\zeta_n=\lambda_n^{-1}\norm{\bunder{\boldsymbol{t}}_n^*}
\norm{\bunder{\boldsymbol{x}}_{n+1}-\bunder{\boldsymbol{x}}_n}\leq
\varepsilon^{-1}\sup_{j\in\NN}\norm{\bunder{\boldsymbol{t}}_j^*}
\norm{\bunder{\boldsymbol{x}}_{n+1}-\bunder{\boldsymbol{x}}_n}.
\end{equation}
\item
If $\bunder{\boldsymbol{t}}_n^*\neq 0$ and $\zeta_n>
\beta\norm{\bunder{\boldsymbol{t}}_n^*}^2$, then $\theta_n=\beta$
and $\norm{\bunder{\boldsymbol{t}}_n^*}=(\lambda_n\beta)^{-1}
\norm{\bunder{\boldsymbol{x}}_{n+1}-\bunder{\boldsymbol{x}}_n}
\leq(\varepsilon\beta)^{-1}
\norm{\bunder{\boldsymbol{x}}_{n+1}-\bunder{\boldsymbol{x}}_n}$.
Hence, \eqref{e:zK} yields
\begin{equation}
\zeta_n\leq(\varepsilon\beta)^{-1}
\norm{\bunder{\boldsymbol{x}}_{n+1}-\bunder{\boldsymbol{x}}_n}
\sup_{j\in\NN}\norm{\bunder{\boldsymbol{x}}_j
-\bunder{\boldsymbol{z}}}+\omega_n.
\end{equation}
\item
Otherwise, $\bunder{\boldsymbol{t}}_n^*\neq 0$ and $\zeta_n\leq 0$.
\end{itemize} 
Altogether,
\begin{equation*}
\zeta_n\leq\dfrac{\max\brk[c]2{
\sup_{j\in\NN}\norm{\bunder{\boldsymbol{t}}_j^*},
\beta^{-1}\sup_{j\in\NN}\norm{\bunder{\boldsymbol{x}}_j
-\bunder{\boldsymbol{z}}}}}{\varepsilon}
\norm{\bunder{\boldsymbol{x}}_{n+1}-\bunder{\boldsymbol{x}}_n}
+\abs{\omega_n}\to 0.
\end{equation*}
Therefore, it follows from \eqref{e:Del2} and
\eqref{e:pconver} that
\begin{equation}
\label{e:61111}
(\forall\iii)(\forall\kkk)\quad
x_{i,n}-a_{i,n}\to 0\quad\text{and}\quad 
v_{k,n}^*-b_{k,n}^*\to 0,
\end{equation}
which proves \ref{t:7iii-}. In turn, \eqref{e:ex}, \eqref{e:sform},
and \eqref{e:pconver} yield
$s_{i,n}^*\to0$ and $s_{k,n}\to0$. 
Finally, it is clear that
$\bunder{\boldsymbol{e}}_n\to\bunder{\boldsymbol{0}}$ and
$\bunder{\boldsymbol{e}}_n^*\to\bunder{\boldsymbol{0}}$.
Altogether, we obtain
\begin{equation}
\label{e:76}
\bunder{\boldsymbol{x}}_n-\bunder{\boldsymbol{w}}_n
-\bunder{\boldsymbol{e}}_n\to\bunder{\boldsymbol{0}},
\quad\text{and}\quad
\bunder{\boldsymbol{s}}_n^*+\bunder{\boldsymbol{e}}_n^*
\to\bunder{\boldsymbol{0}},
\end{equation}
and we conclude by invoking Theorem~\ref{t:5}\ref{t:5iv}.
\end{proof}

\end{document}